\documentclass[11pt]{amsart}
\usepackage{amsmath,amssymb,amsthm}
\usepackage[margin=1.1in]{geometry}
\usepackage[dvipsnames]{xcolor}
\usepackage[colorlinks=true,linkcolor=MidnightBlue,citecolor=MidnightBlue,urlcolor=MidnightBlue]{hyperref}
\usepackage{booktabs}

\newtheorem{theorem}{Theorem}[section]
\newtheorem{lemma}[theorem]{Lemma}
\newtheorem{proposition}[theorem]{Proposition}
\newtheorem{corollary}[theorem]{Corollary}
\theoremstyle{definition}
\newtheorem{definition}[theorem]{Definition}
\newtheorem{setting}[theorem]{Setting}
\theoremstyle{remark}
\newtheorem{remark}[theorem]{Remark}
\numberwithin{equation}{section}

\newcommand{\cO}{\mathcal O}
\newcommand{\cA}{\mathcal A}
\newcommand{\cB}{\mathcal B}
\newcommand{\R}{\mathbb R}

\title[Fejes T\'oth's angle-sum conjecture for seven lines]{Fejes T\'oth's angle-sum conjecture for at most seven lines in $\R^3$, with an application to $p$-frame potentials}

\author{Radel Ben-Av}
\address{School of Computer Science, Holon Institute of Technology, Holon 5810201, Israel}
\email{benavr@hit.ac.il}

\author{Xuemei Chen}
\address{Department of Mathematics and Statistics, University of North Carolina Wilmington, Wilmington, NC 28409, USA}
\email{chenxuemei@uncw.edu}

\author{Assaf Goldberger}
\address{School of Mathematical Sciences, Tel Aviv University, Tel Aviv 69978, Israel}
\email{assafg@tauex.tau.ac.il}

\author{Kasso Okoudjou}
\address{Department of Mathematics, Tufts University, 177 College Avenue, Medford, MA 02155, USA}
\email{kasso.okoudjou@tufts.edu}


\begin{document}

\begin{abstract}
For $M$ lines through the origin of $\R^3$, L.~Fejes T\'oth conjectured in
1959 that the sum of the pairwise acute angles is at most $\frac{\pi}{2}t_3(M)$,
where $t_3(M)$ is the number of edges of the balanced complete tripartite graph
on $M$ vertices. We give a self-contained, computer-free proof for every
$M\le7$. The case $M=7$, with maximum $8\pi$, was open. The proof works with an
\emph{extremal} maximizer (fewest distinct directions, then most perpendicular
pairs). A triad-removal inequality reduces every configuration containing
three mutually perpendicular lines to $M-3$ lines. In the remaining cases the
graph of perpendicular pairs has girth at least $5$, and for $M\le7$ only four
such graphs occur. Two of them are bounded directly; the other two, a theta
graph and the $7$-cycle, are excluded by convexity along explicit deformations
and by a first-order improvement. As a consequence, for $0<p\le1$ and seven
unit vectors in $\R^3$ the $p$-frame potential $\sum_{i<j}|\langle x_i,x_j\rangle|^p$
is at least $5$, with equality exactly for the orthonormal basis repeated
$3+2+2$ times.
\end{abstract}

\maketitle

\section{Introduction}\label{sec:intro}

For two lines $\ell,\ell'$ through the origin of $\R^3$ we write
$\theta(\ell,\ell')\in[0,\pi/2]$ for the acute angle between them; if $u\in\ell$
and $u'\in\ell'$ are unit vectors, then $\cos\theta(\ell,\ell')=|\langle u,u'\rangle|$.
For a family $L=(\ell_1,\dots,\ell_M)$ of lines put
\[
  S(L)=\sum_{1\le i<j\le M}\theta(\ell_i,\ell_j),\qquad S^*_M=\max_L S(L).
\]
The maximum exists by compactness. Let $t_3(M)$ be the number of edges of the
complete tripartite graph on $M$ vertices with parts as equal as possible. If
the lines are distributed as evenly as possible among the three axes of an
orthonormal basis, every pair of lines on different axes is perpendicular, and
$S=\frac{\pi}{2}t_3(M)$. Fejes T\'oth~\cite{FT} conjectured that this is optimal:

\begin{equation}\label{eq:conj}
  S^*_M=\frac{\pi}{2}\,t_3(M)\qquad(M\ge1).
\end{equation}

The analogous conjecture in $\R^d$, with $t_d(M)$, was stated
in~\cite{FT} for $d=3$ and later for all $d$; see~\cite{BM}. Fejes T\'oth
proved~\eqref{eq:conj} for $M\le6$ and showed $S^*_M\le\frac{\pi}{5}M^2(1+o(1))$
\cite{FT,BM}. Fodor, V\'igh and Zarn\'ocz~\cite{FVZ} improved the asymptotic
constant to $\frac{3\pi}{16}$, and Bilyk and Matzke~\cite{BM} obtained further
improvements for the corresponding energy integral; the only dimension in
which the conjecture is settled for all $M$ is $d=2$ (the planar case),
see~\cite{BM}. Lim and McCann~\cite{LM} embedded the conjecture into a
one-parameter family of problems and proved optimality and uniqueness in a
limiting case. As far as we know, \eqref{eq:conj} was open for every $M\ge7$
in $\R^3$.

\subsection{Main results}
For small $M$ the Tur\'an numbers are
\[
  t_3(M)=0,1,3,5,8,12,16,21,27\qquad(M=1,\dots,9).
\]

\begin{theorem}\label{thm:main}
Conjecture~\eqref{eq:conj} holds for every $M\le7$. In particular, for any seven
lines $\ell_1,\dots,\ell_7$ through the origin of $\R^3$,
\[
  \sum_{1\le i<j\le7}\theta(\ell_i,\ell_j)\ \le\ 8\pi,
\]
with equality, for instance, for $(e_3,e_3,e_3,e_1,e_1,e_2,e_2)$, where
$e_1,e_2,e_3$ is an orthonormal basis.
\end{theorem}

For $M\le6$ this recovers Fejes T\'oth's results; our proof treats all
$M\le7$ uniformly and uses no computer. Maximizers are not unique for $M=7$
(Remark~\ref{rem:nonunique}).

The \emph{$p$-frame potential} of unit vectors $x_1,\dots,x_M\in\R^d$ is
$E_p(x)=\sum_{i<j}|\langle x_i,x_j\rangle|^p$. For $p=2$ its minimizers are the
unit-norm tight frames (Benedetto and Fickus~\cite{BF}); the potential has been
studied for general $p$ in~\cite{EO,CGGKO,BGMPV,XX,BCGKO} and the references
there. For $0<p\le2$, Ehler and Okoudjou~\cite{EO} determined the minimizing
probability measures and the discrete minimizers when $M$ is a multiple of $d$;
for other $M$ the discrete minimizers are known only in special cases, e.g.\
$M=d+1$~\cite{XX} and $d=2$ for a range of $p$~\cite{BCGKO}. Since $\cos^p\theta\ge1-\frac{2}{\pi}\theta$
for $0<p\le1$, Theorem~\ref{thm:main} gives:

\begin{corollary}\label{cor:pframe}
Let $2\le M\le7$ and $0<p\le1$. For unit vectors $x_1,\dots,x_M\in\R^3$,
\[
  \sum_{1\le i<j\le M}|\langle x_i,x_j\rangle|^p\ \ge\ \binom M2-t_3(M),
\]
and equality holds if and only if, up to signs, the $x_i$ are distributed as
evenly as possible among the vectors of an orthonormal basis. In particular,
for seven vectors the minimum is $5$, attained exactly by an orthonormal basis
whose vectors are repeated $3,2,2$ times.
\end{corollary}

For $M\in\{3,6\}$ this is contained in~\cite{EO}.
Numerically, the configuration $3+2+2$ remains the minimizer for seven vectors
up to $p\approx1.7777$, after which it is replaced by other configurations
(Section~\ref{sec:pframe}).

\subsection{Method}
The proof has three steps. (1) Distributing the lines evenly over an
orthonormal basis gives a configuration with three directions and
$S=\frac{\pi}{2}t_3(M)$; for $M=7$ this is $S=8\pi$ (Lemma~\ref{lem:lower}). (2) A
configuration with at most two directions has $S<\frac{\pi}{2}t_3(M)$
(Lemma~\ref{lem:twodir}). (3) The main work is to show that configurations
with at least three directions satisfy $S\le\frac{\pi}{2}t_3(M)$. For this we
analyse an \emph{extremal} maximizer $L^*$: among all maximizers it has the
fewest distinct directions, and among those the most perpendicular pairs of
directions (Section~\ref{sec:extremal}). First-order and convexity arguments
show that its \emph{orthogonality graph} $\cO$ has minimum degree at least $2$
and no $4$-cycle (Lemmas~\ref{lem:vertex} and~\ref{lem:noC4}). If $\cO$
contains a triangle, i.e.\ $L^*$ contains three mutually perpendicular lines,
the triad inequality $\theta(x,e_1)+\theta(x,e_2)+\theta(x,e_3)\le\pi$ reduces
the problem to $M-3$ lines (Proposition~\ref{prop:frame}). Otherwise $\cO$ has
girth at least $5$, and for $M\le7$ it is one of $C_5,C_6,C_7$ or a theta graph
$\Theta$ (Lemma~\ref{lem:girth5}). The cycles $C_5$ and $C_6$ are bounded
directly by Gauss's pentagramma mirificum relations and a path inequality.
The cases $\Theta$ and $C_7$ do not admit such bounds: they come arbitrarily
close to $8\pi$ near the boundary of their configuration spaces. We exclude
them by exhibiting deformations along which $S$ is convex
(Sections~\ref{sec:slides}--\ref{sec:theta}) and, for $C_7$, a single line whose
displacement increases $S$ to first order (Section~\ref{sec:C7}).

\subsection{Organization}
Section~\ref{sec:prelim} fixes notation; Section~\ref{sec:toolkit} collects
spherical inequalities; Section~\ref{sec:extremal} studies extremal maximizers
for arbitrary $M$; Section~\ref{sec:reduction} contains the triad-removal
inequality and the graph reduction; Sections~\ref{sec:slides}--\ref{sec:C7}
treat $\Theta$ and $C_7$; Section~\ref{sec:proofmain} proves
Theorem~\ref{thm:main}; Section~\ref{sec:pframe} proves
Corollary~\ref{cor:pframe}.

\section{Preliminaries}\label{sec:prelim}

A \emph{line} is a one-dimensional subspace of $\R^3$, often identified with
one of its unit vectors; all statements are independent of that choice. We
write $\ell\perp\ell'$ if $\theta(\ell,\ell')=\pi/2$. For a line $n$, $n^\perp$
is the orthogonal plane, also regarded as the great circle of lines (or unit
vectors) perpendicular to $n$. An \emph{orthogonal triad} (briefly, a \emph{triad}) is a triple of
pairwise perpendicular lines; we avoid the word ``frame'' for this notion to
prevent confusion with the frame potential of Section~\ref{sec:pframe}. For unit vectors $a,b$ we write $\angle(a,b)\in[0,\pi]$.

\begin{lemma}[First variation of an angle]\label{lem:firstvar}
Let $u(t)$ be a $C^1$ path of unit vectors with $u(0)=u$ and $u'(0)=\xi$ (so
$\xi\perp u$), and let $w$ be a line.
\begin{enumerate}
\item[(a)] If $\theta(u,w)\in(0,\pi/2)$, let $\tilde w$ be the unit vector of
  $w$ with $\langle\tilde w,u\rangle>0$, and let
  $p_w:=(\tilde w-\langle\tilde w,u\rangle u)/\sin\theta(u,w)$ be the unit
  tangent vector at $u$ pointing towards $w$. Then
  $\frac{d}{dt}\theta(u(t),w)|_{t=0}=-\langle\xi,p_w\rangle$.
\item[(b)] If $w\perp u$, then
  $\theta(u(t),w)=\frac{\pi}{2}-|\langle\xi,\tilde w\rangle|\,t+o(t)$ as
  $t\downarrow0$.
\item[(c)] If $w$ is the line of $u$, then $\theta(u(t),w)=|\xi|\,t+o(t)$.
\end{enumerate}
\end{lemma}

\begin{proof}
(a) Near $t=0$, $\theta(u(t),w)=\arccos\langle u(t),\tilde w\rangle$, whose
derivative is $-\langle\xi,\tilde w\rangle/\sin\theta=-\langle\xi,p_w\rangle$
because $\langle\xi,u\rangle=0$. (b) $\theta=\frac{\pi}{2}-\arcsin|\langle u(t),\tilde w\rangle|$
and $\langle u(t),\tilde w\rangle=t\langle\xi,\tilde w\rangle+o(t)$. (c) is
clear.
\end{proof}

\paragraph{Configurations.}
A \emph{configuration} is an $M$-tuple $L=(\ell_1,\dots,\ell_M)$ of lines. Its
\emph{directions} are the distinct lines $d_1,\dots,d_m$ occurring in $L$, with
multiplicities $n_1,\dots,n_m\ge1$, $\sum_a n_a=M$, so that
$S(L)=\sum_{a<b}n_an_b\,\theta(d_a,d_b)$. The \emph{orthogonality graph}
$\cO=\cO(L)$ has the directions as vertices and an edge $ab$ whenever
$d_a\perp d_b$. We write $N(a)$ for the neighbourhood of $a$ and $e(L)$ for the
number of edges. A triangle in $\cO$ is the same as a triad of directions.

\section{Spherical toolkit}\label{sec:toolkit}

\begin{lemma}[Triad bound]\label{lem:frame}
If $e_1,e_2,e_3$ is an orthogonal triad, then
$\theta(x,e_1)+\theta(x,e_2)+\theta(x,e_3)\le\pi$ for every line $x$.
\end{lemma}

\begin{proof}
Put $c_i=\cos\theta_i=|\langle x,e_i\rangle|$ and $s_i=\sin\theta_i$, so that
$\sum c_i^2=1$, $s_1^2=c_2^2+c_3^2$ and $s_2^2=c_1^2+c_3^2$. Then
$s_1^2s_2^2=c_1^2c_2^2+c_3^2\le(c_1c_2+c_3)^2$, so
$\cos(\theta_1+\theta_2)=c_1c_2-s_1s_2\ge-c_3=\cos(\pi-\theta_3)$. Both
$\theta_1+\theta_2$ and $\pi-\theta_3$ lie in $[0,\pi]$, hence
$\theta_1+\theta_2\le\pi-\theta_3$.
\end{proof}

\begin{lemma}[Path lemma]\label{lem:path}
If $a\perp b$, $b\perp c$ and $c\perp d$, then
$\cos\theta(a,d)=\sin\theta(a,c)\,\sin\theta(b,d)$. Consequently
$\theta(a,c)+\theta(b,d)+\theta(a,d)\le\pi$.
\end{lemma}

\begin{proof}
Take $b=e_3$, $a=(\cos\varphi,\sin\varphi,0)$, $c=(\cos\psi,\sin\psi,0)$ and
$d=\cos\chi\,e_3+\sin\chi\,(-\sin\psi,\cos\psi,0)$. Then
$\langle a,d\rangle=\sin\chi\sin(\varphi-\psi)$, while
$\sin\theta(a,c)=|\sin(\varphi-\psi)|$ and $\sin\theta(b,d)=|\sin\chi|$.
For the inequality let $p=\theta(a,c)$, $q=\theta(b,d)$. If $p+q\le\pi/2$ then
$\theta(a,d)\le\pi/2\le\pi-p-q$. Otherwise $\pi-p-q\in[0,\pi/2)$ and
$\cos(\pi-p-q)=\sin p\sin q-\cos p\cos q\le\cos\theta(a,d)$.
\end{proof}

\begin{lemma}[Convexity along great circles]\label{lem:convex}
Let $w$ be a line and $u(\varphi)=\cos\varphi\,p+\sin\varphi\,q$ with $p\perp q$
unit vectors. On every interval on which $u(\varphi)$ is never perpendicular to
$w$, the function $\varphi\mapsto\theta(u(\varphi),w)$ is convex.
\end{lemma}

\begin{proof}
Write $\langle u(\varphi),w\rangle=A\cos(\varphi-\varphi_0)$ with $A\in[0,1]$.
If $A=0$ the function is constant. Otherwise we may assume
$\cos\psi>0$, $\psi=\varphi-\varphi_0\in(-\pi/2,\pi/2)$, and
$\theta=\arccos(A\cos\psi)$. If $A=1$, $\theta=|\psi|$. If $A<1$,
$\theta''=A(1-A^2)\cos\psi\,(1-A^2\cos^2\psi)^{-3/2}\ge0$.
\end{proof}

\begin{lemma}[Pentagon lemma; Gauss's pentagramma mirificum~\cite{G}]\label{lem:pentagon}
Let $\ell_0,\dots,\ell_4$ (indices mod $5$) be lines with $\ell_k\perp\ell_{k+1}$
for all $k$, and put $\delta_k=\theta(\ell_{k-1},\ell_{k+1})$.
\begin{enumerate}
\item[(a)] $\cos\delta_k=\sin\delta_{k+2}\sin\delta_{k+3}$ for every $k$.
\item[(b)] If all $\delta_k\in(0,\pi/2)$, then with
  \[
    H(\beta,\gamma):=\arctan(\tan\beta\cos\gamma)+\arctan(\tan\gamma\cos\beta)
    +\arcsin(\sin\beta\sin\gamma)-\beta-\gamma
  \]
  we have $\sum_k\delta_k=\frac{3\pi}{2}-H(\delta_1,\delta_0)=\frac{3\pi}{2}-H(\delta_4,\delta_0)$.
\item[(c)] For fixed $\gamma\in(0,\pi/2)$, $\beta\mapsto H(\beta,\gamma)$ is
  concave on $[0,\pi/2]$ and vanishes at both endpoints. Hence $H\ge0$, and
  under the hypothesis of (b), $\sum_k\delta_k\le\frac{3\pi}{2}$.
\end{enumerate}
\end{lemma}

\begin{proof}
(a) Apply Lemma~\ref{lem:path} to $\ell_{k+1}\perp\ell_{k+2}\perp\ell_{k+3}\perp\ell_{k+4}=\ell_{k-1}$.

(b) Put $t=\delta_0$, $\sigma=\delta_1$. By (a), $\cos\delta_3=\sin t\sin\sigma$,
so $\delta_3=\frac{\pi}{2}-\arcsin(\sin\sigma\sin t)$. Next
$\sin\delta_4=\cos\sigma/\sin\delta_3=(1+\tan^2\sigma\cos^2t)^{-1/2}$, so
$\delta_4=\frac{\pi}{2}-\arctan(\tan\sigma\cos t)$; similarly
$\sin\delta_2=\cos\delta_4/\sin\sigma=(1+\tan^2t\cos^2\sigma)^{-1/2}$, using
$\cos^2\sigma+\sin^2\sigma\cos^2t=\cos^2t+\sin^2t\cos^2\sigma$, so
$\delta_2=\frac{\pi}{2}-\arctan(\tan t\cos\sigma)$. Adding gives
$\frac{3\pi}{2}-H(\sigma,t)$; the relabelling $\ell_k\mapsto\ell_{-k}$ gives the
second expression.

(c) With $s=\sin\gamma$, $c=\cos\gamma$ and $\Delta=1-s^2\sin^2\beta$,
\[
  \partial_\beta H=\frac{c(1-s\sin\beta)}{\Delta}+\frac{s\cos\beta}{\sqrt\Delta}-1,\qquad
  \partial_\beta^2H=-\frac{sc\cos\beta(1-s\sin\beta)^2}{\Delta^2}-\frac{sc^2\sin\beta}{\Delta^{3/2}}\le0,
\]
and $H(0,\gamma)=H(\pi/2,\gamma)=0$.
\end{proof}

\begin{lemma}[Rungs]\label{lem:rungs}
Let $E,E'$ be lines with $t:=\theta(E,E')\in(0,\pi/2)$ and let $N$ be the line
perpendicular to both. Let $U,V$ be lines with $U\perp E$, $U\perp V$,
$V\perp E'$, and $\sigma:=\theta(N,U)\in(0,\pi/2)$. Then
$\alpha:=\theta(N,V)\in(0,\pi/2)$, and:
\begin{enumerate}
\item[(a)] $\tan\sigma\tan\alpha=1/\cos t$; in particular $\sigma+\alpha>\pi/2$;
\item[(b)] $\cos\theta(U,E')=\sin t\sin\sigma$ and $\cos\theta(V,E)=\sin t\sin\alpha$;
\item[(c)] $\theta(U,E')+\theta(V,E)+\sigma+\alpha=\frac{3\pi}{2}-t-H(\sigma,t)=\frac{3\pi}{2}-t-H(\alpha,t)$;
\item[(d)] $\sigma\mapsto\alpha(\sigma)=\frac{\pi}{2}-\arctan(\cos t\tan\sigma)$ and
  its inverse $\alpha\mapsto\sigma(\alpha)$ (given by the same formula) are
  decreasing and concave on $(0,\pi/2)$.
\end{enumerate}
\end{lemma}

\begin{proof}
$N,E,U,V,E'$ is a cycle of consecutive perpendicular lines with diagonals
$\delta_0=t$, $\delta_1=\sigma$, $\delta_2=\theta(E,V)$, $\delta_3=\theta(U,E')$,
$\delta_4=\alpha$. If $\alpha=0$ then $\cos\sigma=\sin\delta_3\sin\alpha=0$,
impossible; if $\alpha=\pi/2$ then $0=\cos\alpha=\sin\sigma\sin\delta_2$ forces
$V=E$, but $V\perp E'\not\perp E$. Also $\cos\delta_3=\sin t\sin\sigma$ and
$\cos\delta_2=\sin t\sin\alpha$ lie in $(0,1)$, so all diagonals lie in
$(0,\pi/2)$ and Lemma~\ref{lem:pentagon} applies, giving (b) and (c). From
$\cos\sigma=\sin\delta_3\sin\alpha$ and $\cos\alpha=\sin\sigma\sin\delta_2$,
$\cos\sigma\cos\alpha=\sin\sigma\sin\alpha\sin\delta_2\sin\delta_3=\sin\sigma\sin\alpha\cos t$,
which is (a). For (d), with $k=\cos t$ and $D=\cos^2\sigma+k^2\sin^2\sigma$,
$\frac{d}{d\sigma}\arctan(k\tan\sigma)=k/D$ and
$\frac{d^2}{d\sigma^2}\arctan(k\tan\sigma)=k(1-k^2)\sin2\sigma/D^2\ge0$.
\end{proof}

\begin{lemma}\label{lem:composition}
If $h$ is concave on an interval $I$ and $g$ is convex and non-increasing on an
interval containing $h(I)$, then $g\circ h$ is convex on $I$.
\end{lemma}

\begin{proof}
$g(h(\lambda x+(1-\lambda)y))\le g(\lambda h(x)+(1-\lambda)h(y))\le\lambda g(h(x))+(1-\lambda)g(h(y))$.
\end{proof}

\section{Extremal maximizers and the structure of the proof}\label{sec:extremal}

In this section $M\ge3$ is arbitrary.

\begin{definition}\label{def:extremal}
A configuration $L$ of $M$ lines with $S(L)=S^*_M$ is an \emph{extremal
maximizer} if its number $m$ of directions is minimal among all maximizers, and
$e(L)$ is maximal among maximizers with $m$ directions.
\end{definition}

Extremal maximizers exist, since there are finitely many possible values of
$m$ and $e$. We begin with two elementary statements.

\begin{lemma}[Three directions attain the bound]\label{lem:lower}
Distribute $M$ lines as evenly as possible among the three axes of an
orthonormal basis. The resulting configuration has three directions and
$S=\frac{\pi}{2}t_3(M)$. Hence $S^*_M\ge\frac{\pi}{2}t_3(M)$. For $M=7$ this is the
configuration $(e_3,e_3,e_3,e_1,e_1,e_2,e_2)$ with $S=8\pi$.
\end{lemma}

\begin{proof}
Pairs of lines on different axes are perpendicular and pairs on the same axis
contribute $0$, so $S$ is $\frac{\pi}{2}$ times the number of edges of the
balanced complete tripartite graph.
\end{proof}

\begin{lemma}[Two directions do not suffice]\label{lem:twodir}
If a configuration of $M\ge3$ lines has at most two directions, then
$S\le\frac{\pi}{2}\lfloor M^2/4\rfloor<\frac{\pi}{2}t_3(M)$. For $M=7$:
$S\le6\pi<8\pi$. Consequently every maximizer, and in particular every
extremal maximizer, has $m\ge3$ directions.
\end{lemma}

\begin{proof}
With directions of multiplicities $n_1+n_2=M$, $S=n_1n_2\,\theta(d_1,d_2)\le
\frac{\pi}{2}n_1n_2\le\frac{\pi}{2}\lfloor M^2/4\rfloor$. If $p\ge q$ are the parts of a
balanced bipartition, then $p\ge2$, and the tripartition $(p-1,1,q)$ has
$pq+p-1>pq$ edges, so $\lfloor M^2/4\rfloor<t_3(M)$. The last claim follows from
Lemma~\ref{lem:lower}.
\end{proof}

\subsection*{Structure of the proof}
By Lemmas~\ref{lem:lower} and~\ref{lem:twodir}, Theorem~\ref{thm:main} is
equivalent to the following statement:
\begin{quote}
$(\star)$ \emph{For $M\le7$, every configuration of $M$ lines with at least three
directions satisfies $S\le\frac{\pi}{2}t_3(M)$.}
\end{quote}
It suffices to prove $(\star)$ for one extremal maximizer $L^*$, because
$S(L^*)=S^*_M$. The rest of the paper does this. Write $m\ge3$ for the number
of directions of $L^*$. We first show that every vertex of $\cO(L^*)$ has degree
at least $2$ and that $\cO(L^*)$ has no $4$-cycle
(Lemmas~\ref{lem:vertex} and~\ref{lem:noC4}). Then:
\begin{itemize}
\item if $\cO(L^*)$ contains a triangle, i.e.\ $L^*$ contains an orthogonal
  triad, the triad-removal inequality (Proposition~\ref{prop:frame}) reduces
  $(\star)$ to $M-3$ lines; this always happens when $m\le4$;
\item otherwise $m\ge5$ and $\cO(L^*)$ is $C_5$, $C_6$, $C_7$ or a theta graph
  $\Theta$ (Lemma~\ref{lem:girth5}). The cycles $C_5$ and $C_6$ are bounded
  directly (Lemma~\ref{lem:C5C6}); $\Theta$ and $C_7$ cannot occur
  (Sections~\ref{sec:slides}--\ref{sec:C7}).
\end{itemize}

Throughout the rest of this section $L^*$ is an extremal maximizer of $M$ lines
with directions $d_a$, multiplicities $n_a$ and orthogonality graph $\cO$.

\begin{lemma}[Exit principle]\label{lem:exit}
Let $L(\varphi)$, $\varphi\in[\varphi_-,\varphi_+]$ with $\varphi_-<0<\varphi_+$,
be a continuous family of configurations with $L(0)=L^*$, such that for
$\varphi\in(\varphi_-,\varphi_+)$ coincident lines of $L^*$ stay coincident,
distinct directions stay distinct, and perpendicular pairs of directions stay
perpendicular. Suppose that at each endpoint two distinct directions coincide
or a pair of directions not perpendicular in $L^*$ becomes perpendicular. If
$S(L(\varphi))$ is convex on $(\varphi_-,\varphi_+)$, possibly after a monotone
reparametrization, then $L^*$ is not an extremal maximizer.
\end{lemma}

\begin{proof}
By continuity and convexity, $S(L^*)\le\max\{S(L(\varphi_\pm))\}$, so an
endpoint configuration $L'$ is a maximizer. Either $L'$ has fewer directions,
or it has the same number and $e(L')>e(L^*)$. Both contradict extremality.
\end{proof}

\begin{lemma}[First variation at a maximizer]\label{lem:firstvarmax}
Let $a$ be a direction and $\xi$ a unit tangent vector at $d_a$. For
$b\notin N(a)\cup\{a\}$ let $p_b$ be the unit tangent vector at $d_a$ pointing
towards $d_b$, and put $G_a=-\sum_{b\notin N(a)\cup\{a\}}n_bp_b$. If one copy of
$d_a$ moves with initial velocity $\xi$ while all other lines stay fixed, then
$S$ changes by
\[
  t\Bigl[(n_a-1)+\langle G_a,\xi\rangle-\sum_{b\in N(a)}n_b|\langle\xi,d_b\rangle|\Bigr]+o(t)\qquad(t\downarrow0),
\]
and the bracket is $\le0$ for every $\xi$.
\end{lemma}

\begin{proof}
Apply Lemma~\ref{lem:firstvar}(c) to the $n_a-1$ other copies of $d_a$, (b) to
the neighbours and (a) to all other lines.
\end{proof}

\begin{lemma}[Splitting condition]\label{lem:splitting}
If $n_a\ge2$, then $\sum_{b\in N(a)}n_b|\langle\xi,d_b\rangle|\ge n_a-1$ for
every unit tangent vector $\xi$ at $d_a$.
\end{lemma}

\begin{proof}
Add the inequalities of Lemma~\ref{lem:firstvarmax} for $\xi$ and $-\xi$.
\end{proof}

\begin{corollary}\label{cor:split2}
If $n_a\ge2$ and $N(a)=\{b,c\}$ with $bc\notin E(\cO)$, then $n_b,n_c\ge n_a$.
\end{corollary}

\begin{proof}
The tangent plane at $d_a$ contains $d_b,d_c$. For $\xi$ in it with
$\xi\perp d_b$ we have $|\langle\xi,d_c\rangle|=\sin\theta(d_b,d_c)<1$, so
Lemma~\ref{lem:splitting} gives $n_c>n_a-1$; similarly for $b$.
\end{proof}

\begin{lemma}[Vertex lemma]\label{lem:vertex}
Every direction of $L^*$ has at least two neighbours in $\cO$.
\end{lemma}

\begin{proof}
Recall $m\ge3$ (Lemma~\ref{lem:twodir}). Suppose $a$ has at most one neighbour. Let $C=d_b^\perp$ if $a$ has the
neighbour $b$, and otherwise any great circle through $d_a$. Move all copies of
$d_a$ together along $C$, keeping the other lines fixed. Then
$S(\varphi)=\mathrm{const}+n_a\sum_{w\neq a}n_w\theta(d_a(\varphi),d_w)$; the
term $w=b$ is constant, and the others are convex by Lemma~\ref{lem:convex} as
long as $d_a(\varphi)$ is not perpendicular to $d_w$. Let
$(\varphi_-,\varphi_+)$ be the maximal interval around $0$ on which
$d_a(\varphi)$ neither becomes perpendicular to nor coincides with any $d_w$,
$w\notin\{a,b\}$. Such $w$ exist since $m\ge3$, and the circle $C$ meets
$d_w^\perp$, so the interval is bounded. Lemma~\ref{lem:exit} gives a
contradiction.
\end{proof}

\begin{lemma}\label{lem:noC4}
$\cO$ contains no $4$-cycle.
\end{lemma}

\begin{proof}
If $ac,cb,bd,da$ were edges, then $d_c$ and $d_d$ would both be perpendicular
to the plane spanned by the distinct lines $d_a,d_b$, so $d_c=d_d$.
\end{proof}

\begin{lemma}[Cycles]\label{lem:cycle}
If $\cO$ is a cycle $C_m$ with $m\ge5$, then all multiplicities are equal; in
particular $m$ divides $M$.
\end{lemma}

\begin{proof}
Let $k=\max_an_a$, attained at $a$. If $k\ge2$, the two neighbours of $a$ are
not adjacent, so by Corollary~\ref{cor:split2} both have multiplicity $k$.
Repeating the argument along the cycle shows that all multiplicities equal $k$.
\end{proof}

\section{Triads, girth and the reduction}\label{sec:reduction}

\begin{proposition}[Triad removal]\label{prop:frame}
Let $M\ge4$. If a configuration $L$ of $M$ lines contains three pairwise
perpendicular lines, then
\[
  S(L)\le S^*_{M-3}+(M-3)\pi+\frac{3\pi}{2}.
\]
In particular, if \eqref{eq:conj} holds for $M-3$, then
$S(L)\le\frac{\pi}{2}t_3(M)$.
\end{proposition}

\begin{proof}
Let $F=\{f_1,f_2,f_3\}\subset L$ be the perpendicular lines and
$L'=L\setminus F$ (copies of the $f_i$ may occur in $L'$). The pairs inside $F$
contribute $\frac{3\pi}{2}$, the pairs inside $L'$ at most $S^*_{M-3}$, and by
Lemma~\ref{lem:frame} each $x\in L'$ satisfies $\sum_i\theta(x,f_i)\le\pi$. For
the second statement note $t_3(M)=t_3(M-3)+2(M-3)+3$: adding one vertex to each
part of the balanced tripartite graph on $M-3$ vertices adds $3$ edges among the
new vertices and $2(M-3)$ edges to the old ones.
\end{proof}

\begin{lemma}\label{lem:girth5}
Let $\Gamma$ be a graph on at most $7$ vertices with minimum degree at least
$2$ and no cycle of length $3$ or $4$. Then $\Gamma$ is $C_5$, $C_6$, $C_7$, or
the graph $\Theta$ on $\{0,\dots,6\}$ with edges
\[
  01,\ 05,\ 06,\ 12,\ 23,\ 34,\ 36,\ 45
\]
(two vertices $0,3$ of degree $3$ joined by the paths $0\,6\,3$, $0\,1\,2\,3$ and $0\,5\,4\,3$).
\end{lemma}

\begin{proof}
If all degrees equal $2$, $\Gamma$ is a disjoint union of cycles of length at
least $5$; two of them need $10$ vertices. Otherwise let $v$ have degree $d\ge3$.
Its neighbours are pairwise non-adjacent; each neighbour $u$ has a second
neighbour $w_u\notin N(v)\cup\{v\}$, and $w_u\ne w_{u'}$ for $u\ne u'$ (else
$v,u,w_u,u'$ is a $4$-cycle). So $\Gamma$ has at least $1+2d\ge7$ vertices,
whence $d=3$ and the vertex set is $\{v,u_1,u_2,u_3,w_1,w_2,w_3\}$. An edge
$u_iw_j$ ($i\ne j$) would give the $4$-cycle $v,u_i,w_j,u_j$, and an edge
$u_iu_j$ a triangle, so each $w_i$ has a neighbour among the $w$'s. A
triangle-free graph on three vertices with no isolated vertex is a path, say
$w_1w_2w_3$, and $\Gamma=\Theta$ with degree-$3$ vertices $v$ and $w_2$.
\end{proof}

\begin{lemma}\label{lem:C5C6}
Let $L$ be a configuration of $m$ distinct lines.
\begin{enumerate}
\item[(a)] If $m=5$ and $\cO(L)=C_5$, then $S(L)\le4\pi=\frac{\pi}{2}t_3(5)$.
\item[(b)] If $m=6$ and $\cO(L)=C_6$, then $S(L)\le6\pi=\frac{\pi}{2}t_3(6)$.
\end{enumerate}
\end{lemma}

\begin{proof}
(a) Label the lines cyclically. Five pairs are perpendicular; the other five
are the diagonals of Lemma~\ref{lem:pentagon}, which lie in $(0,\pi/2)$ since
the lines are distinct and $C_5$ has no chords. Hence
$S\le\frac{5\pi}{2}+\frac{3\pi}{2}$.

(b) Label the lines $\ell_0,\dots,\ell_5$ cyclically. For each $i$,
Lemma~\ref{lem:path} applied to $\ell_i\perp\ell_{i+1}\perp\ell_{i+2}\perp\ell_{i+3}$
gives $\theta(\ell_i,\ell_{i+2})+\theta(\ell_{i+1},\ell_{i+3})+\theta(\ell_i,\ell_{i+3})\le\pi$.
In the sum of these six inequalities, each of the nine non-adjacent pairs
appears exactly twice, so the non-adjacent pairs contribute at most $3\pi$, and
$S\le3\pi+3\pi$.
\end{proof}

\begin{remark}
A configuration with an \emph{axis} (a direction perpendicular to all other
directions) needs no separate treatment: if $a$ is an axis and $b\ne a$ is
another direction of an extremal maximizer, then $b$ has a second neighbour
$c\ne a$ (Lemma~\ref{lem:vertex}), and $a,b,c$ is a triangle.
\end{remark}

\section{Slides}\label{sec:slides}

\begin{setting}[Slides]\label{set:slides}
Let $E,E'$ be lines with $t:=\theta(E,E')\in(0,\pi/2)$, and $N$ the line
perpendicular to both. Fix unit vectors $n\in N$, $e\in E$, put $q=e\times n$,
and for $s\in(0,\pi/2)$ let $U(s)=\cos s\,n+\sin s\,q\in E^\perp$ and $V(s)$ the
line perpendicular to $U(s)$ and $E'$ (well defined since $E'\not\perp E$).
Then $(U(s),V(s))$ satisfies the hypotheses of Lemma~\ref{lem:rungs}, with
$\theta(N,U(s))=s$ and $\alpha(s):=\theta(N,V(s))=\frac{\pi}{2}-\arctan(\cos t\tan s)$.
As $s$ increases, $U$ moves with unit speed along $E^\perp$ away from $N$, and
$V$ moves with unit speed in the parameter $\alpha$ along $E'^\perp$ towards
$N$. Every pair $(U,V)$ as in Lemma~\ref{lem:rungs} lies on such a
\emph{slide} (choose the sign of $q$).
\end{setting}

\begin{lemma}[Slide lemma]\label{lem:slide}
In Setting~\ref{set:slides}, let $\cA,\cB$ be finite families of lines,
$\lambda,\mu\in\R$, and
\[
  \Phi(s)=-H(s,t)+\Bigl[\sum_{f\in\cA}\theta(U(s),f)-\lambda s\Bigr]
  +\Bigl[\sum_{g\in\cB}\theta(V(s),g)-\mu\,\alpha(s)\Bigr].
\]
Let $J\subset(0,\pi/2)$ be an open interval on which no $\theta(U(s),f)$
($f\in\cA$) and no $\theta(V(s),g)$ ($g\in\cB$) equals $\pi/2$.
\begin{enumerate}
\item[(i)] If $s\mapsto\sum_\cA\theta(U(s),f)-\lambda s$ is non-increasing on
  $J$, then $\Phi$ is a convex function of $\alpha$ on $\alpha(J)$.
\item[(ii)] If $\alpha\mapsto\sum_\cB\theta(V,g)-\mu\alpha$ is non-increasing on
  $\alpha(J)$, then $\Phi$ is a convex function of $s$ on $J$.
\end{enumerate}
\end{lemma}

\begin{proof}
By Lemma~\ref{lem:rungs}(c), $H(s,t)=H(\alpha(s),t)$, so $-H$ is convex in $s$
and in $\alpha$ (Lemma~\ref{lem:pentagon}(c)). The first bracket is convex in
$s$ and the second in $\alpha$ (Lemma~\ref{lem:convex}). For (i), the first
bracket is a convex non-increasing function of the concave function $s(\alpha)$
(Lemma~\ref{lem:rungs}(d)), hence convex in $\alpha$ by
Lemma~\ref{lem:composition}. Part (ii) is symmetric.
\end{proof}

\begin{corollary}[Slides at an extremal maximizer]\label{cor:slides}
Let $L^*$ be an extremal maximizer of $M$ lines. Suppose $L^*$ contains lines
$E,E',U,V$ of multiplicity $1$ as in Lemma~\ref{lem:rungs}, with
$\theta(N,U)\in(0,\pi/2)$, and that the only perpendicular pairs of $L^*$
involving $U$ or $V$ are $U\perp E$, $U\perp V$, $V\perp E'$. Let $R$ be the
family of the other $M-4$ lines, and set $(\cA,\lambda)=(R,1)$ if $N\notin R$
and $(\cA,\lambda)=(R\setminus\{N\},0)$ if $N\in R$. If $\cA$ contains a line
$W\in E^\perp$ such that $\theta(U(s),W)$ decreases as $s$ increases at the
current position, and $|\cA|\le\lambda+2$, then $L^*$ is not an extremal
maximizer. The same holds with the roles of $(U,E,s)$ and $(V,E',\alpha)$
exchanged.
\end{corollary}

\begin{proof}
Move $(U,V)$ along the slide through the current position $s_0$. By
Lemma~\ref{lem:rungs}(c),
\[
  S=\mathrm{const}-H(s,t)+\Bigl[\sum_{f\in R}\theta(U,f)-s\Bigr]+\Bigl[\sum_{g\in R}\theta(V,g)-\alpha\Bigr],
\]
and if $N\in R$ its two terms cancel the $-s$ and $-\alpha$; so
$S=\mathrm{const}+\Phi$ with $\cB=\cA$, $\mu=\lambda$. Let $J\ni s_0$ be the
maximal open subinterval of $(0,\pi/2)$ on which no angle between $U$ or $V$
and a line of $R$ equals $0$ or $\pi/2$. Since $W$ and $U$ lie on the same
great circle, $\frac{d}{ds}\theta(U(s),W)=\pm1$, with sign changes only where
the angle is $0$ or $\pi/2$; so it equals $-1$ on $J$. The other $|\cA|-1$
terms have derivative at most $1$, so
$\frac{d}{ds}\bigl(\sum_\cA\theta(U,f)-\lambda s\bigr)\le|\cA|-2-\lambda\le0$, and
$S$ is convex in $\alpha$ on $\alpha(J)$ by Lemma~\ref{lem:slide}(i). At an
endpoint of $J$ a coincidence or a new perpendicularity with a line of $R$
appears; at $s\to0$ we get $U\to N\perp E'$, and at $s\to\pi/2$ we get
$V\to N\perp E$. The pairs $U\perp E$, $U\perp V$, $V\perp E'$ persist, so
Lemma~\ref{lem:exit} applies.
\end{proof}

\section{The theta graph}\label{sec:theta}

In this section and the next, $L^*$ is an extremal maximizer of seven lines;
by Theorem~\ref{thm:main}'s example, $S(L^*)=S^*_7\ge8\pi$.

Let $\cO(L^*)=\Theta$, so $L^*$ consists of seven distinct lines
$\ell_0,\dots,\ell_6$ whose only perpendicular pairs are
$\ell_0\perp\ell_1,\ell_5,\ell_6$; $\ell_3\perp\ell_2,\ell_4,\ell_6$;
$\ell_1\perp\ell_2$; $\ell_4\perp\ell_5$. Put $E=\ell_0$, $E'=\ell_3$,
$t=\theta(E,E')\in(0,\pi/2)$; then $N=\ell_6$. Let $A:=E^\perp\ni\ell_1,\ell_5,N$
and $B:=E'^\perp\ni\ell_2,\ell_4,N$. The pairs $(U_1,V_1):=(\ell_1,\ell_2)$ and
$(U_2,V_2):=(\ell_5,\ell_4)$ satisfy the hypotheses of Lemma~\ref{lem:rungs};
put $\sigma_k=\theta(N,U_k)$, $\alpha_k=\theta(N,V_k)$, which lie in
$(0,\pi/2)$. For $k\in\{1,2\}$ let $k'$ be the other index. For the slide of
$(U_k,V_k)$ we have $R=\{N,U_{k'},V_{k'}\}$, so $\cA=\{U_{k'},V_{k'}\}$ and
$\lambda=0$. Consider:
\begin{enumerate}
\item[$(X_k)$] $\theta(U_k,U_{k'})$ decreases when $U_k$ moves along $A$ away from $N$;
\item[$(Y_k)$] $\theta(V_k,V_{k'})$ decreases when $V_k$ moves along $B$ away from $N$.
\end{enumerate}

\begin{lemma}\label{lem:thetaA}
None of $(X_1),(X_2),(Y_1),(Y_2)$ holds.
\end{lemma}

\begin{proof}
If $(X_k)$ holds, Corollary~\ref{cor:slides} applies with $W=U_{k'}$ and
$|\cA|=2=\lambda+2$; if $(Y_k)$ holds, it applies with the roles exchanged and
$W=V_{k'}$.
\end{proof}

\begin{lemma}\label{lem:thetaB}
At least one of $(X_1),(X_2),(Y_1),(Y_2)$ holds.
\end{lemma}

\begin{proof}
Parametrize $A$ by $\R/\pi\mathbb Z$ with $N$ at $0$; then $U_k$ sits at
$\varphi_k\in(-\pi/2,\pi/2)\setminus\{0\}$ with $|\varphi_k|=\sigma_k$,
$\varphi_1\ne\varphi_2$ and $|\varphi_1-\varphi_2|\ne\pi/2$. Condition $(X_k)$
holds iff $\varphi_{k'}-\varphi_k\in\operatorname{sgn}(\varphi_k)\cdot(0,\pi/2)\pmod\pi$.
If $\varphi_1,\varphi_2$ have the same sign, one of $(X_1),(X_2)$ holds. If
$\varphi_1>0>\varphi_2$, both are equivalent to $\varphi_1-\varphi_2>\pi/2$,
i.e.\ to $\sigma_1+\sigma_2>\pi/2$. So if $(X_1),(X_2)$ both fail then
$\sigma_1+\sigma_2<\pi/2$, and likewise if $(Y_1),(Y_2)$ both fail then
$\alpha_1+\alpha_2<\pi/2$. If all four failed, then
$\sum_k(\sigma_k+\alpha_k)<\pi$, contradicting Lemma~\ref{lem:rungs}(a).
\end{proof}

\begin{proposition}\label{prop:theta}
No extremal maximizer of seven lines has orthogonality graph $\Theta$.
\end{proposition}

\begin{proof}
Lemmas~\ref{lem:thetaA} and~\ref{lem:thetaB} contradict each other.
\end{proof}

\section{The seven-cycle}\label{sec:C7}

Let $\cO(L^*)=C_7$: seven distinct lines $\ell_0,\dots,\ell_6$ (indices mod
$7$) with $\ell_i\perp\ell_{i+1}$ and no other perpendicular pairs. Put
$x_i:=\theta(\ell_{i-1},\ell_{i+1})$ and $y_i:=\theta(\ell_i,\ell_{i+3})$, all
in $(0,\pi/2)$. Then $S=\frac{7\pi}{2}+\sum_ix_i+\sum_iy_i$, and
Lemma~\ref{lem:path} gives
\begin{equation}\label{eq:cosy}
  \cos y_i=\sin x_{i+1}\sin x_{i+2}.
\end{equation}
Let $m_i$ be the line perpendicular to $\ell_i$ and $\ell_{i+3}$; it is not a
line of $L^*$.

\subsection{Slides}
For each $j$ apply Setting~\ref{set:slides} with $E=\ell_j$, $E'=\ell_{j+3}$
($t=y_j$), $N=m_j$, $(U,V)=(\ell_{j+1},\ell_{j+2})$. Here
$\sigma=\theta(m_j,\ell_{j+1})\in(0,\pi/2)$: $\sigma=0$ would give
$\ell_{j+1}\perp\ell_{j+3}$, and since Lemma~\ref{lem:path} gives
$\cos\sigma=\sin x_{j+2}\sin\theta(\ell_{j+2},m_j)$, $\sigma=\pi/2$ would force
$\ell_{j+2}=m_j\perp\ell_j$. The other lines are $R=\{\ell_{j+4},\ell_{j+5},\ell_{j+6}\}$,
so $\cA=R$, $\lambda=1$, and $W:=\ell_{j-1}$ lies on $E^\perp$.

\begin{definition}
Slide $j$ is \emph{favourable} if $\theta(\ell_{j+1},\ell_{j-1})$ decreases when
$\ell_{j+1}$ moves along $\ell_j^\perp$ away from $m_j$.
\end{definition}

\begin{lemma}\label{lem:nofav}
No slide is favourable.
\end{lemma}

\begin{proof}
Corollary~\ref{cor:slides} with $W=\ell_{j-1}$ and $|\cA|=3=\lambda+2$.
\end{proof}

\subsection{Angle types and signs}
For a unit vector $u\in\ell_i$ let $p_{i\to j}$ ($j=i\pm2$) be the unit tangent
vector at $u$ pointing towards $\ell_j$, and
$\gamma_i:=\angle(p_{i\to i-2},p_{i\to i+2})$; it does not depend on the choice
of $u$.

\begin{lemma}\label{lem:angletype}
$\gamma_i\in\{x_i,\pi-x_i\}$, and $\gamma_i=\pi-x_i$ iff slide $i-1$ is not
favourable. Consequently, by Lemma~\ref{lem:nofav},
\begin{equation}\label{eq:gamma}
  \gamma_i=\pi-x_i\qquad\text{for all }i.
\end{equation}
\end{lemma}

\begin{proof}
$p_{i\to i-2}\perp\ell_{i-1}$ and $p_{i\to i+2}\perp\ell_{i+1}$; in the plane
$u^\perp$, which contains $\ell_{i\pm1}$, these are the normals of
$\ell_{i\mp1}$, which meet at angle $x_i$. In slide $i-1$ ($E=\ell_{i-1}$,
$E'=\ell_{i+2}$, $U=\ell_i$), let $\xi$ be the unit tangent of $\ell_{i-1}^\perp$
at $u$ in the direction of increasing $\sigma=\theta(m_{i-1},\ell_i)$. By
Lemma~\ref{lem:rungs}(b), $\cos\theta(\ell_i,\ell_{i+2})=\sin y_{i-1}\sin\sigma$,
so $\langle\xi,p_{i\to i+2}\rangle>0$. As $\ell_{i-1}^\perp$ passes through
$\ell_{i-2}$, $\xi=\pm p_{i\to i-2}$, and slide $i-1$ is favourable iff
$\xi=+p_{i\to i-2}$, i.e.\ iff $\gamma_i=x_i$.
\end{proof}

\begin{lemma}\label{lem:signs}
Assume \eqref{eq:gamma}. There are unit vectors $v_i\in\ell_i$ and a sign
$\varepsilon$ with
\begin{equation}\label{eq:cross}
  v_{i+1}=\varepsilon\,\frac{v_i\times v_{i+2}}{\sin x_{i+1}},
\end{equation}
\begin{equation}\label{eq:inner}
  \langle v_i,v_{i+2}\rangle=\cos x_{i+1}>0,\qquad
  \langle v_i,v_{i+3}\rangle=\sin x_{i+1}\sin x_{i+2}=\cos y_i>0.
\end{equation}
After a reflection, which preserves $S$, $\cO$ and \eqref{eq:gamma} and flips
$\varepsilon$, we may assume $\varepsilon=1$.
\end{lemma}

\begin{proof}
Follow the closed path $k\mapsto\ell_{2k}$ and choose unit vectors
$q_k\in\ell_{2k}$ with $\langle q_k,q_{k+1}\rangle>0$; then $q_{k+7}=hq_k$ for a
sign $h$. Since $\ell_{2(k+4)}=\ell_{2k+1}\perp\ell_{2k},\ell_{2k+2}$,
$q_{k+4}=s_k\,(q_k\times q_{k+1})/|q_k\times q_{k+1}|$ for signs $s_k$.

\emph{$s_{k-1}=s_k$:} let $\tau_{\rm in}$ be the unit velocity at $q_k$ of the
minor arc from $q_{k-1}$, and $\tau_{\rm out}$ that of the minor arc from $q_k$
to $q_{k+1}$. Then $-\tau_{\rm in},\tau_{\rm out}$ point towards
$\ell_{2k-2},\ell_{2k+2}$, so by \eqref{eq:gamma}
$\angle(\tau_{\rm in},\tau_{\rm out})=x_{2k}$. From
$q_{k\mp1}=\cos x_{2k\mp1}q_k\mp\sin x_{2k\mp1}\tau_{\rm in/out}$ we get
$q_{k+3}=s_{k-1}q_k\times\tau_{\rm in}$ and $q_{k+4}=s_kq_k\times\tau_{\rm out}$,
so $\langle q_{k+3},q_{k+4}\rangle=s_{k-1}s_k\cos x_{2k}>0$.

\emph{$h=1$:} $q_{k+7}\times q_{k+8}=q_k\times q_{k+1}$ gives
$s\,\frac{q_k\times q_{k+1}}{|\cdot|}=q_{k+11}=hq_{k+4}=hs\frac{q_k\times q_{k+1}}{|\cdot|}$.

So $v_{2k}:=q_k$ is well defined on $\mathbb Z/7$ and satisfies
\eqref{eq:cross} with $\varepsilon=s$ and the first part of \eqref{eq:inner}.
For the second, compute $\det(v_i,v_{i+1},v_{i+2})$ as
$-\varepsilon\sin x_{i+1}$ by \eqref{eq:cross} at $i$, and as
$-\varepsilon\langle v_i,v_{i+3}\rangle/\sin x_{i+2}$ by \eqref{eq:cross} at
$i+1$, which gives $v_{i+1}\times v_{i+2}=\varepsilon(\langle v_{i+1},v_{i+3}\rangle v_{i+1}-v_{i+3})/\sin x_{i+2}$;
then use \eqref{eq:cosy}. A reflection $\rho$ satisfies
$\rho(a\times b)=-\rho a\times\rho b$.
\end{proof}

\subsection{The local picture at one line}
Assume \eqref{eq:cross} with $\varepsilon=1$ and \eqref{eq:inner}. Fix $i$,
write $x=x_i$, and put $e:=v_{i-1}$, $f:=v_i\times v_{i-1}$; then $(e,f)$ is an
orthonormal basis of $v_i^\perp$ with $v_i\times e=f$, $v_i\times f=-e$. Let
$p_{\pm2},p_{\pm3}$ be the unit tangent vectors at $v_i$ pointing towards
$\ell_{i\pm2},\ell_{i\pm3}$.

\begin{lemma}\label{lem:local}
Define $a,b\in(0,\pi/2)$ by $\sin a=\cos y_{i+3}/\sin y_i$ and
$\sin b=\cos x_{i-2}/\sin y_{i-3}$. Then
\begin{enumerate}
\item[(a)] $v_{i+1}=\cos x\,e+\sin x\,f$;
\item[(b)] $p_{-2}=f$ and $p_{+2}=\sin x\,e-\cos x\,f$;
\item[(c)] $p_{+3}=\sin a\,e+\cos a\,f$, and $a+x<\pi/2$;
\item[(d)] $p_{-3}=\sin b\,e-\cos b\,f$ and $b>x$; $w:=b-x\in(0,\pi/2)$
  satisfies $\sin w=\cos y_{i+1}/\sin y_{i-3}$;
\item[(e)] $\kappa:=a+x+w=a+b$ satisfies $\cos\kappa=\cot y_i\cot y_{i-3}$;
  in particular $\kappa<\pi/2$.
\end{enumerate}
\end{lemma}

\begin{proof}
(a) $\langle v_{i+1},e\rangle=\cos x$, and \eqref{eq:cross} at $i-1$ gives
$e\times v_{i+1}=\sin x\,v_i$. (b) $p_{-2}=\pm f$ and
$\langle v_{i-2},f\rangle=\det(v_{i-2},v_i,v_{i-1})=\langle v_{i-1},v_{i-2}\times v_i\rangle=\sin x_{i-1}>0$;
$p_{+2}=\pm(\sin x\,e-\cos x\,f)$ and $\langle v_{i+2},e\rangle=\cos y_{i-1}>0$.
(c) Let $m=v_i\times v_{i+3}/\sin y_i$. Then
$\langle m,f\rangle=\langle v_{i+3},v_{i-1}\rangle/\sin y_i=\sin a$ and, by
\eqref{eq:cross} at $i+1$,
$\langle m,v_{i+1}\rangle=-\sin x_{i+2}\cos x_{i+1}/\sin y_i<0$. Writing
$m=m_ee+\sin a\,f$ this forces $m_e<0$, so $m=-\cos a\,e+\sin a\,f$ and
$\cos(a+x)>0$; finally $p_{+3}=(v_{i+3}-\cos y_iv_i)/\sin y_i=m\times v_i$.
(d) Let $m'=v_{i-3}\times v_i/\sin y_{i-3}$. Using
$v_{i-1}\times v_{i-3}=-\sin x_{i-2}v_{i-2}$ (from \eqref{eq:cross} at $i-3$),
$\langle m',e\rangle=-\sin x_{i-2}\cos x_{i-1}/\sin y_{i-3}<0$ and
$\langle m',f\rangle=-\langle v_{i-3},v_{i-1}\rangle/\sin y_{i-3}=-\sin b$, so
$m'=-\cos b\,e-\sin b\,f$ and $p_{-3}=v_i\times m'$. Moreover
$\langle m',v_i\times v_{i+1}\rangle=-\cos y_{i+1}/\sin y_{i-3}<0$, and the left
side equals $\sin(x-b)$. (e) $\langle m,m'\rangle=\cos(a+b)$, and, since
$\langle v_{i+3},v_{i-3}\rangle=\langle v_{i+3},v_{i+4}\rangle=0$,
$\langle m,m'\rangle=\langle v_i,v_{i-3}\rangle\langle v_{i+3},v_i\rangle/(\sin y_i\sin y_{i-3})=\cot y_i\cot y_{i-3}\in(0,1)$.
\end{proof}

\begin{lemma}\label{lem:moves}
Moving $\ell_i$ along $\ell_{i-1}^\perp$ with initial velocity $-f$ changes $S$
at the rate $D_A=1-\cos x+\cos a-\cos(x+w)-\sin x$; moving it along
$\ell_{i+1}^\perp$ with initial velocity $-p_{+2}$ changes $S$ at the rate
$D_B=1-\cos x+\cos w-\cos(x+a)-\sin x$.
\end{lemma}

\begin{proof}
By Lemma~\ref{lem:firstvar}(a) the four smooth angles change at the rates
$\langle f,p\rangle$, $p\in\{p_{-2},p_{+2},p_{+3},p_{-3}\}$, namely $1$,
$-\cos x$, $\cos a$, $-\cos(x+w)$; the right angle with $\ell_{i+1}$ opens at
rate $|\langle f,v_{i+1}\rangle|=\sin x$ by Lemma~\ref{lem:firstvar}(b). For the
second motion the rates are $1$, $-\cos x$, $-\cos(x+a)$, $\cos w$ and
$-|\langle p_{+2},e\rangle|=-\sin x$.
\end{proof}

\begin{lemma}\label{lem:maxD}
With $a,w>0$ and $\kappa<\pi/2$,
$\max(D_A,D_B)\ge2\sin\frac x2\bigl(\sin\frac\kappa2-\cos\frac x2+\sin\frac x2\bigr)$.
In particular, if
\begin{equation}\label{eq:improve}
  \cot y_i\cot y_{i-3}<2\sin x_i-1,
\end{equation}
then $\max(D_A,D_B)>0$.
\end{lemma}

\begin{proof}
Fix $s=a+w$. If $a\le w$ then $D_A\ge D_B$, and $D_A$ decreases in $a$ (with
$w=s-a$), so $D_A\ge D_A|_{a=s/2}=1-\cos x-\sin x+\cos\frac s2-\cos(x+\frac s2)$;
the case $a\ge w$ is symmetric. Use
$\cos\frac s2-\cos(x+\frac s2)=2\sin\frac\kappa2\sin\frac x2$ and
$1-\cos x-\sin x=2\sin\frac x2(\sin\frac x2-\cos\frac x2)$. The bound is positive
iff $\sin\frac\kappa2>\cos\frac x2-\sin\frac x2$, i.e.\ (squaring positive
quantities) iff $\cos\kappa<2\sin x-1$; now use Lemma~\ref{lem:local}(e).
\end{proof}

\subsection{The largest angle}

\begin{lemma}\label{lem:largex}
Assume \eqref{eq:cross} and \eqref{eq:inner}, and let $X=\max_jx_j$, attained
at $j=i$. Then (a) $X\ge X_0:=2\arctan\frac12$ (so $\sin X_0=\frac45$,
$\cos X_0=\frac35$), and (b) \eqref{eq:improve} holds at $i$.
\end{lemma}

\begin{proof}
(a) By \eqref{eq:cosy} and $\arccos=\frac\pi2-\arcsin$,
\begin{equation}\label{eq:SG}
  S(L^*)=7\pi+G(x),\qquad G(x):=\sum_{i\in\mathbb Z/7}\bigl(x_i-\arcsin(\sin x_i\sin x_{i+1})\bigr).
\end{equation}
Suppose $X<X_0$, so $x\in Q:=[0,X_0]^7$. For $\alpha\in[0,1]$, the function
$h_\alpha(t)=\arcsin(\alpha\sin t)$ satisfies
$h_\alpha''(t)=-\alpha(1-\alpha^2)\sin t\,(1-\alpha^2\sin^2t)^{-3/2}\le0$ on
$[0,X_0]$, so $G$ is convex in each coordinate separately, and its maximum on
$Q$ is attained at a vertex $x'$. Let $k$ be the number of coordinates of $x'$
equal to $X_0$ and $m$ the number of cyclically adjacent pairs of such
coordinates; then $G(x')=kX_0-m\alpha_0$ with $\alpha_0=\arcsin\frac{16}{25}$,
and $m\ge2k-7$. Since $X_0<0.9292$ (by $\arctan\frac12\le\frac12-\frac1{24}+\frac1{160}$)
and $\alpha_0\ge0.64$, we have $X_0<2\alpha_0$, so
$G(x')\le\max(3X_0,\,4X_0-\alpha_0)<\max(2.79,\,3.08)<\pi$. Hence
$S(L^*)<8\pi\le S^*_7$, a contradiction.

(b) $\phi(X)=2\sin X-1-\cos X$ is increasing with $\phi(X_0)=0$, so
$\cos X\le2\sin X-1$. By Lemma~\ref{lem:local}(e) at $i$,
$\cot y_i\cot y_{i-3}=\cos\kappa_i<\cos X\le2\sin x_i-1$, since
$\kappa_i=a_i+X+w_i>X$.
\end{proof}

\begin{remark}
The same argument gives $S\le\frac{13\pi}{2}+4X+\arccos(\sin^2X)$ whenever all
$x_i\le X$ and $X\le2\arcsin(\sin^2X)$ (i.e.\ $X\ge31.3^\circ$), with equality
in the degenerate limit $x=(X,0,X,0,X,X,0)$; hence in fact $X\ge55.79^\circ$
for a maximizer of type $C_7$.
\end{remark}

\begin{proposition}\label{prop:C7}
No extremal maximizer of seven lines has orthogonality graph $C_7$.
\end{proposition}

\begin{proof}
By Lemmas~\ref{lem:nofav} and~\ref{lem:angletype}, \eqref{eq:gamma} holds;
Lemma~\ref{lem:signs} gives \eqref{eq:cross} with $\varepsilon=1$ and
\eqref{eq:inner}; Lemma~\ref{lem:largex} gives an index with
\eqref{eq:improve}; by Lemma~\ref{lem:maxD} one of the moves of
Lemma~\ref{lem:moves} increases $S$ to first order, contradicting maximality.
\end{proof}

\section{Proof of Theorem~\ref{thm:main}}\label{sec:proofmain}

By Lemma~\ref{lem:lower} it remains to prove $S^*_M\le\frac{\pi}{2}t_3(M)$, i.e.\
statement $(\star)$ of Section~\ref{sec:extremal}. We use induction on $M$. For
$M\le3$ it is trivial, since $t_3(M)=\binom M2$ and every angle is at most
$\pi/2$. Let $4\le M\le7$, and let $L^*$ be an extremal maximizer; it has
$m\ge3$ directions by Lemma~\ref{lem:twodir}. By Lemmas~\ref{lem:vertex}
and~\ref{lem:noC4}, $\cO(L^*)$ has minimum degree at least $2$ and no $4$-cycle.
\begin{enumerate}
\item[(i)] If $\cO(L^*)$ contains a triangle, then
  $S(L^*)\le\frac{\pi}{2}t_3(M)$ by Proposition~\ref{prop:frame} and the induction
  hypothesis for $M-3$.
\item[(ii)] Otherwise $\cO(L^*)$ is $C_5$, $C_6$, $C_7$ or $\Theta$
  (Lemma~\ref{lem:girth5}), so $m\ge5$. By Lemma~\ref{lem:cycle}, a cycle $C_m$
  forces $M=m$ and all lines distinct. For $C_5$ and $C_6$,
  Lemma~\ref{lem:C5C6} gives $S(L^*)\le\frac{\pi}{2}t_3(M)$. The graphs $\Theta$
  and $C_7$ have seven vertices, so $M=7$, and they are excluded by
  Propositions~\ref{prop:theta} and~\ref{prop:C7}.
\end{enumerate}
In all cases $S^*_M=S(L^*)\le\frac{\pi}{2}t_3(M)$. \qed

\begin{remark}\label{rem:nonunique}
For $M=7$ maximizers are not unique. Besides $(e_3^3,e_1^2,e_2^2)$, the value
$8\pi$ is attained by three lines on $e_3$ and two perpendicular pairs in
$e_3^\perp$ at an arbitrary relative angle, and by two lines on $e_3$ and five
equally spaced lines in $e_3^\perp$ (planar angle sum $5\cdot\frac\pi5+5\cdot\frac{2\pi}5=3\pi$).
In the last example no three lines are mutually perpendicular. This
non-uniqueness is why we work with extremal maximizers.
\end{remark}

\begin{remark}
Numerically, the $C_7$ family contains configurations with $S$ up to about
$7.996\pi$, approached near the boundary of the family; an inequality
certificate for it would have to be tight at the boundary. The argument above
avoids this by combining convexity (Lemma~\ref{lem:nofav}) with a first-order
improvement (Lemma~\ref{lem:maxD}).
\end{remark}

\begin{remark}[Larger $M$]
Proposition~\ref{prop:frame} shows that \eqref{eq:conj} for $M-3$ implies it
for every configuration of $M$ lines containing a triad. Hence, for every $M$,
the conjecture reduces to excluding extremal maximizers whose orthogonality
graph has minimum degree at least $2$ and girth at least $5$, with
multiplicities constrained by Lemma~\ref{lem:splitting}.
\end{remark}

\section{$p$-frame potentials}\label{sec:pframe}

\begin{proof}[Proof of Corollary~\ref{cor:pframe}]
Let $\theta_{ij}=\theta(x_i,x_j)$. For $0<p\le1$ and $\theta\in[0,\pi/2]$,
\[
  \cos^p\theta\ \ge\ \cos\theta\ \ge\ 1-\tfrac{2}{\pi}\theta,
\]
the second inequality by concavity of $\cos$ on $[0,\pi/2]$. Both are
equalities at $\theta\in\{0,\pi/2\}$, and the second is strict on $(0,\pi/2)$.
Summing and using Theorem~\ref{thm:main},
\[
  \sum_{i<j}|\langle x_i,x_j\rangle|^p\ \ge\ \binom M2-\frac2\pi\sum_{i<j}\theta_{ij}
  \ \ge\ \binom M2-t_3(M).
\]
If equality holds, every $\theta_{ij}$ lies in $\{0,\pi/2\}$, so the distinct
directions are pairwise orthogonal, hence at most three, with multiplicities
$n_1,n_2,n_3$ (some possibly $0$), and $\sum_{a<b}n_an_b=t_3(M)$. By the
uniqueness of the Tur\'an graph (the product sum is strictly increased by
moving a line from a larger to a smaller class when they differ by at least
$2$) the multiplicities are as equal as possible. Conversely such
configurations attain the bound.
\end{proof}

\begin{remark}
(a) For $M=7$ the minimum is $\binom72-16=5$. (b) For $M=3,6$, a multiple of the dimension, the minimizers were determined
in~\cite{EO} for all $0<p\le2$. For $M=7$ we are not
aware of a previous result. (c) The inequality
$\cos^p\theta\ge1-\frac2\pi\theta$ fails for $p>1$ near $\theta=\pi/2$, so the
corollary does not extend this way to $p>1$. Numerically, for seven vectors the
configuration $3+2+2$ remains a minimizer for $p$ up to about $1.7777$; beyond
that, other configurations perform better (numerically, five of the seven
vectors become coplanar), and at
$p=2$ the minimum is $\frac{14}{3}$, attained by tight frames~\cite{BF}.
\end{remark}

\subsection*{Acknowledgements}
Parts of this work, including the search
for arguments, numerical experiments and the preparation of the manuscript,
were carried out with the assistance of an AI system (Claude, Anthropic). All
arguments have been checked by the authors.

\end{document}